\documentclass[11pt,leqno]{amsart}
\usepackage{amsthm,amsfonts,amssymb,amsmath,amscd,latexsym}
\usepackage{graphicx,exscale,cite,epsfig}

\usepackage{hyperref,xcolor}
\usepackage{fullpage}

\renewcommand{\geq}{\geqslant}
\renewcommand{\leq}{\leqslant}

\def\eps{\varepsilon}

\newcommand\ba{\begin{equation}\begin{aligned}}
\newcommand\ea{\end{aligned}\end{equation}}
\newcommand{\be}{\begin{equation}}
\newcommand{\ee}{\end{equation}}

\newtheorem{theorem}{Theorem}[section]

\newtheorem{lemma}[theorem]{Lemma}

\newtheorem*{definition*}{Definition}

\DeclareMathOperator{\tah}{th}
\theoremstyle{remark}

\newtheorem*{remark*}{Remark}

\numberwithin{equation}{section}

\begin{document}

\title{Small-amplitude	 finite-depth Stokes waves are longitudinally unstable}

\author{Zhao Yang}
\address{State Key Laboratory of Mathematical Sciences, Academy of Mathematics and Systems Science, Chinese Academy of Sciences, Beijing 100190, China.}
\email{yangzhao@amss.ac.cn}
\thanks{}

\date{\today}

\begin{abstract}
We prove that Stokes waves of sufficiently small amplitude are spectrally unstable to longitudinal perturbations, regardless of their period and the finite depth of the fluid. By scaling, we may normalize the period to $2\pi$, so that the rescaled depth $h$ is the product of the original wave number and fluid depth. We consider the high-frequency instability index $\beta_1^{(2)}(h)$ of Berti, Corsi, Maspero and Ventura, whose nonvanishing guarantees the bifurcation of an unstable isola at the first high-frequency resonance. Using a simultaneous enclosure method that combines mathematical analysis with validated numerics, we prove that $\beta_1^{(2)}(h)\neq 0$ for $h\in(0,0.1]$. For $h\in[0.1,1.5]$, we verify its nonvanishing by standard interval arithmetic. This gives a computer-assisted proof of high-frequency instability for $h\in(0,1.5]$. For larger depths, instability follows from the computer-assisted proof of Benjamin--Feir instability by Hur and Yang.
\vspace{0.5em}


\vspace{0.5em}

\end{abstract}

\maketitle 
\section{Introduction}
In two dimensions, Stokes waves \cite{Stokes1847} of small amplitude and period $2\pi/\kappa$ in water of depth $h$ exhibit two types of instability. The first type, as predicted by Benjamin and Feir \cite{Benjamin;BF,BF;BF} and Whitham \cite{Whitham;BF}, is characterized by the growth of long-wavelength perturbations when $\kappa h> \kappa_{\rm BF}\approx 1.363$. This phenomenon has since become known as the Benjamin--Feir modulational instability. The second type, now called high-frequency instability, was observed numerically in 1982 by McLean \cite{mclean_1982,McLean;finite-depth}, who found that even for $\kappa h<\kappa_{\rm BF}$, the wave can be unstable to perturbations with a length scale comparable to that of the unperturbed wave. 

In their 1995 paper, Bridges and Mielke \cite{BM-BF} gave the first rigorous proof of the Benjamin--Feir instability in finite depth. Using a center manifold reduction, they showed that a branch of eigenvalues bifurcates from the origin into the open right half-plane as the Floquet exponent varies from zero. In 2011, employing a Fourier--Floquet--Hill method, Deconinck and Oliveras \cite{DO} resolved numerically the spectral configuration of both types of instability. As illustrated in their Figure 9, the Benjamin--Feir instability appears as a figure eight centered at the origin, while high-frequency instabilities appear as small bubbles centered at nonzero points on the imaginary axis. These computations helped renew interest in the spectral stability of Stokes waves.

In infinite depth, Nguyen and Strauss \cite{Strauss-Nguyen} proved the Benjamin--Feir instability. Berti, Maspero and Ventura \cite{Berti2022} showed that a pair of eigenvalues traces a closed figure eight as the Floquet exponent varies. In their work on finite depth \cite{BMV-BF}, they obtained the same figure eight for $\kappa h>\kappa_{\rm BF}$ and proved that for each fixed $\kappa h<\kappa_{\rm BF}$ the spectrum near the origin is purely imaginary for sufficiently small amplitudes. They subsequently proved modulational instability at the critical depth $\kappa h=\kappa_{\rm BF}$ \cite{BMV24}.

It was Hur and Yang's initial intention in \cite{HY2023} to establish rigorously the existence of the high-frequency bubbles observed numerically by Deconinck and Oliveras \cite{DO}. Using the periodic Evans function approach they developed, they proved that bubble instability occurs at the first high-frequency resonance, where the wave numbers of two Fourier modes differ by $2\kappa$, whenever the index $\mathrm{ind}_2(\kappa)$ is positive\footnote{In \cite{HY2023}, the authors rescale the spatial variables so that $h=1$. Thus their $\kappa$ plays the role of $\kappa h$.}. Their numerical computations suggested that $\mathrm{ind}_2(\kappa)>0$ for all $\kappa>0$ except at $\kappa=1.8494040\ldots$\footnote{Creedon, Deconinck and Trichtchenko \cite{Creedon_Deconinck_Trichtchenko_2022} found the same exceptional value by a formal expansion method.}. As a byproduct, they obtained an alternative proof of the Benjamin--Feir instability whose associated index function $\mathrm{ind}_1(\kappa)$ agrees with those in \cite{BM-BF,BMV-BF} up to nonvanishing factors. Combining mathematical analysis with validated numerics, Hur and Yang \cite[Corollary~5.4]{HY2023} proved that, for $\kappa>0$, $\mathrm{ind}_1(\kappa)>0$ precisely when $\kappa>\kappa_{\rm BF}$, where $\kappa_{\rm BF}$ is the unique positive zero of $\mathrm{ind}_1$ and $1.3627827<\kappa_{\rm BF}<1.3627828$.

The only apparent zero of $\mathrm{ind}_2$, $\kappa=1.8494040\ldots$, thus lies in the Benjamin--Feir unstable regime. This observation led Creedon, Deconinck and Trichtchenko \cite{Creedon_Deconinck_Trichtchenko_2022} and Hur and Yang \cite{HY2023} to conjecture that all Stokes waves of sufficiently small amplitude in water of finite depth are longitudinally unstable\footnote{By considering the second high-frequency resonance as well,  Creedon, Deconinck and Trichtchenko \cite{Creedon_Deconinck_Trichtchenko_2022} formulated the stronger conjecture that all such waves exhibit high-frequency instability.}. In this note we prove the conjecture common to both works by establishing instability at the first high-frequency resonance for $0<\kappa h\leq\kappa_{\rm BF}$.

Three difficulties arise in turning the numerical evidence of Hur and Yang \cite{HY2023} into a proof that $\mathrm{ind}_2(\kappa)>0$ for $0<\kappa\leq\kappa_{\rm BF}$. First, unlike the Benjamin--Feir index $\mathrm{ind}_1$, the high-frequency index $\mathrm{ind}_2$ is defined implicitly as a function of $\kappa$. Its lengthy formula\footnote{As documented in \cite[Section~6.2]{HY2023}, the formulas for the four coefficients $a_{jk}^{(0,2)}$, $j,k=1,2$, occupy $552$~kB.} involves the resonance frequency and the two associated wave numbers, all of which are determined by a nonlinear equation. This makes a direct analytical study of its sign impractical. Second, repeated occurrences of these quantities in the formula can lead to severe overestimation in interval arithmetic, necessitating a very fine subdivision of the $\kappa$-interval. For instance, in \cite[proof of Corollary~6.6]{HY2023}, even on the interval $\left[1.3-10^{-12},1.3+10^{-12}\right]$, they obtained an enclosure of width approximately $5.9\times10^{-4}$ for $\mathrm{ind}_2$. Third, the numerical results in \cite[Figure~2, left panel]{HY2023} suggest that $\mathrm{ind}_2(\kappa)\to0$ as $\kappa\to0^+$. If so, any closed interval enclosing the range of $\mathrm{ind}_2$ on $(0,\kappa_0]$ must contain zero, no matter how small $\kappa_0>0$ is. Direct interval evaluation would then be limited to establishing positivity on compact subintervals of $(0,\kappa_{\rm BF}]$. 

Recently, Berti, Corsi, Maspero and Ventura \cite{berti2024infinitelyisolasmodulationalinstability} constructed an instability index $\beta_1^{(p)}(h)$ for each high-frequency resonance between modes whose wave numbers differ by an integer $p\geq 2$\footnote{Berti et al.\ normalize the period to $2\pi$, so that $\kappa=1$.}.  They proved that if $\beta_1^{(p)}(h)\neq 0$, an unstable isola whose diameter is of order $|\eps|^p$ bifurcates from the corresponding double eigenvalue \cite[Theorem~1.2]{berti2024infinitelyisolasmodulationalinstability}. Here $\eps$ denotes the wave amplitude parameter. See also \cite{BMV25} on the first isola in deep water and \cite{BCMV26} on the asymptotics of $\beta_1^{(p)}(h)$ as $h\to\infty$ for $p=2,3,4$. By scaling, instability for $\kappa\in(0,\kappa_{\rm BF}]$ in the normalization of Hur and Yang is equivalent to instability for $h\in(0,h_{\rm BF}]$ in that of Berti et al., where $h_{\rm BF}=\kappa_{\rm BF}$. Here we need only the first resonance, $p=2$. Writing $\tah x=\tanh x$, we simplify the formula in \cite[Theorem~5.3]{berti2024infinitelyisolasmodulationalinstability} to obtain
\be \label{defbeta}
\beta_1^{(2)}(h)=\beta_1^{(2)}(h,\varphi):=\varphi^{\frac{1}{4}}{\left(\varphi +2\right)}^{\frac{1}{4}}{\tah^{\frac{1}{4}}\left(h\varphi \right)}{\tah^{\frac{1}{4}}\left(h\left(\varphi +2\right)\right)} {\rm ind}(h,\varphi),
\ee
where $\varphi=\varphi(h)$\footnote{In the notation of \cite[Lemma~2.7(ii)]{berti2024infinitelyisolasmodulationalinstability}, $\varphi(h)=\underline{\varphi}(2,h)$.} is the unique positive zero of the resonance function $g(h,\cdot)$, that is,
\be\label{varphi-eq}
g(h,\varphi):=\sqrt{\tah\left(h\left(\varphi +2\right)\right)\left(\varphi +2\right)}-2\sqrt{\tah\left(h\right)}+\sqrt{\varphi \tah\left(h\varphi \right)}=0.
\ee
In \eqref{defbeta}, we have set
\ba\label{defindex}{\rm ind}&(h,\varphi):=\\
&\frac{\Big(\frac{\sqrt{\varphi +2}}{\sqrt{\tah\left(h\left(\varphi +2\right)\right)}}-\frac{\sqrt{\varphi }}{\sqrt{\tah\left(h\varphi \right)}}\Big)\Big(\frac{{\tah\left(h\right)}^2}{2}+\frac{3}{2}\Big)}{4{\tah\left(h\right)}^{\frac{7}{2}}}-\frac{-9{\tah\left(h\right)}^4+14{\tah\left(h\right)}^2+3}{16{\tah\left(h\right)}^4}\\
&-\frac{1}{16}\Big(\frac{\frac{2\sqrt{\varphi +1}}{\sqrt{\tah\left(h\left(\varphi +1\right)\right)}}-\frac{2\sqrt{\varphi +2}}{\sqrt{\tah\left(h\left(\varphi +2\right)\right)}}}{\sqrt{\tah\left(h\right)}}+\frac{2}{\tah\left(2h\right)}\Big)\Big(\frac{\frac{2\sqrt{\varphi +1}}{\sqrt{\tah\left(h\left(\varphi +1\right)\right)}}+\frac{2\sqrt{\varphi }}{\sqrt{\tah\left(h\varphi \right)}}}{\sqrt{\tah\left(h\right)}}+\frac{2}{\tah\left(2h\right)}\Big)\\&\times\sqrt{\varphi +1}\sqrt{\tah\left(h\left(\varphi +1\right)\right)}\left(\sqrt{\tah\left(h\left(\varphi +1\right)\right)}\sqrt{\varphi +1}+\sqrt{\tah\left(h\right)}-\sqrt{\varphi }\sqrt{\tah\left(h\varphi \right)}\right)^{-1}\\
&-\frac{1}{16}\Big(\frac{\frac{2\sqrt{\varphi +1}}{\sqrt{\tah\left(h\left(\varphi +1\right)\right)}}+\frac{2\sqrt{\varphi +2}}{\sqrt{\tah\left(h\left(\varphi +2\right)\right)}}}{\sqrt{\tah\left(h\right)}}-\frac{2}{\tah\left(2h\right)}\Big)\Big(\frac{\frac{2\sqrt{\varphi +1}}{\sqrt{\tah\left(h\left(\varphi +1\right)\right)}}-\frac{2\sqrt{\varphi }}{\sqrt{\tah\left(h\varphi \right)}}}{\sqrt{\tah\left(h\right)}}-\frac{2}{\tah\left(2h\right)}\Big)\\&\times\sqrt{\varphi +1}\sqrt{\tah\left(h\left(\varphi +1\right)\right)}\left(\sqrt{\tah\left(h\left(\varphi +1\right)\right)}\sqrt{\varphi +1}-\sqrt{\tah\left(h\right)}+\sqrt{\varphi }\sqrt{\tah\left(h\varphi \right)}\right)^{-1}.
\ea

Although $\beta_1^{(2)}(h)$ is also defined implicitly through $\varphi(h)$, its expression \eqref{defbeta}--\eqref{defindex} is considerably simpler than that of $\mathrm{ind}_2(\kappa)$, making both analytical and computer-assisted studies more tractable. Moreover, Berti et al.~\cite[Theorem~6.1]{berti2024infinitelyisolasmodulationalinstability} proved that
\[
\beta_1^{(2)}(h)=-\frac{9}{16}h^{-\frac{1}{2}}+\mathcal{O}(h^{\frac{3}{2}})\qquad\text{as }h\to0^+.
\]
Hence $\beta_1^{(2)}(h)<0$ on $(0,h_0]$ for some $h_0>0$. The asymptotic expansion, however, supplies no explicit value of $h_0$. The main difficulty is therefore to obtain an explicit $h_0$ sufficiently large for the remaining interval $[h_0,h_{\rm BF}]$ to be treated by direct interval arithmetic.

In Section~\ref{smallregime}, we develop a \emph{simultaneous enclosure method} for the resonance function $g(h,\varphi)$ and the instability index function $\mathrm{ind}(h,\varphi)$ defined in \eqref{varphi-eq} and \eqref{defindex}, respectively. Using Taylor expansions with interval-valued remainders, we factor out $h^{9/2}$ and $h^{-2}$, respectively, leaving expressions regular at $h=0$. For $h\in(0,0.1]$, we use validated numerics to show that $g$ has opposite signs on two curves of the form $\varphi=\tfrac{1}{2}h^2+ch^4$ and that $\mathrm{ind}$ is strictly negative throughout the region between them. Since these curves enclose the graph of $\varphi(h)$, we conclude that $\beta_1^{(2)}(h)\neq 0$ on $(0,0.1]$ (Theorem~\ref{Thmsmall}). The method may also be useful for studying $\beta_1^{(p)}(h)$ for fixed $p\geq 3$ and, more generally, for determining the sign of implicitly defined functions.

In Section~\ref{largeregime}, we subdivide $[0.1,1.5]$ into finitely many subintervals and proceed as in \cite[pp.~41--42]{HY2023}, applying the Newton--Kantorovich theorem to enclose $\varphi(h)$ and interval arithmetic to verify the nonvanishing of the index on each subinterval. The MATLAB code accompanying the computer-assisted proofs in Sections~\ref{smallregime} and~\ref{largeregime} is available on Zenodo~\cite{Code}. Since $1.5>h_{\rm BF}=\kappa_{\rm BF}$, combining these results with the Benjamin--Feir instability yields the following theorem.

\begin{theorem}
For each $\kappa,h>0$, there exists $\eps_0(\kappa,h)>0$ such that every $2\pi/\kappa$-periodic Stokes wave of amplitude $0<|\eps|<\eps_0(\kappa,h)$ in water of depth $h$ is spectrally unstable to longitudinal perturbations.
\end{theorem}

Here spectral instability means that the $L^2(\mathbb{R})$-spectrum of the linearized operator in the moving frame intersects the open right half-plane.

The maximal growth rates of the Benjamin--Feir and first high-frequency instabilities are both $\mathcal{O}(\eps^2)$, whereas at each fixed resonance $p\geq 3$ the maximal growth rate is $\mathcal{O}(|\eps|^p)$~\cite{BMV-BF,BMV24,berti2024infinitelyisolasmodulationalinstability}. It is therefore natural to ask which of the two instabilities dominates as $\eps\to 0$. Creedon and Deconinck~\cite{creedon_deconinck_2023} compared the coefficients of $\eps^2$ in the formal asymptotic expansions of the two maximal growth rates. Their numerical results place the transition at $\kappa h=1.4308061674\ldots$, with the first high-frequency instability dominant below this value and the Benjamin--Feir instability above it. Both a rigorous justification of the predicted dominance and a validated numerical enclosure of the transition value lie beyond the scope of the present note.

Before closing the introduction, we would like to mention some other recent works on the stability of gravity Stokes waves. For transverse instability, see Creedon, Nguyen and Strauss \cite{creedon2023proof,CNS25,CNS26}, Jiao, Rodrigues, Sun and Yang \cite{JRSY25}, and Berti, Maspero and Radakovic \cite{BMR26}. Chen and Su \cite{CS2023} proved nonlinear modulational instability in deep water.  Rodrigues, Sun and Yang \cite{RSY26} established generic spectral instability for finite-depth Stokes waves of arbitrary amplitude. In forthcoming work, Rodrigues and Sun \cite{RSng} show that this spectral instability implies nonlinear instability for the full water wave equations. For a broader perspective, we refer to Haziot et al.~\cite{review} for a comprehensive survey of traveling water waves, to Berti \cite{Ber26} for recent developments in the long-time dynamics of periodic water waves, and to \cite[Section~1.4]{RSY26} for a detailed account of analytical and numerical studies of the spectral instability of Stokes waves.

\section{Computer-assisted proof of \texorpdfstring{$\beta_1^{(2)}(h)\neq 0$ for $h\in(0,h_0]$}{β₁⁽²⁾(h) ≠ 0 for h ∈ (0, h₀]}}

Throughout this section, we fix $h_0>0$ and let $h\in I_0:=(0,h_0]$. We shall see that one can take $h_0=0.1$.

\medskip
\label{smallregime}
\noindent\textbf{Main idea.} By \cite[(2.28)]{berti2024infinitelyisolasmodulationalinstability} with $p=2$, the unique positive solution $\varphi(h)$ of $g(h,\cdot)=0$ (see \eqref{varphi-eq}) admits the asymptotic expansion
\[
\varphi(h)=\frac{1}{2}h^2-\frac{7}{24}h^4+\mathcal{O}(h^6)\qquad\text{as }h\to0^+.
\]
This suggests seeking an enclosure of $\varphi(h)$ of the form $\tfrac{1}{2}h^2+I_1h^4$, where $I_1$ is a compact interval containing $-\tfrac{7}{24}$. For any compact interval $I_1$ satisfying
\be
\label{defI2}I_2:=I_0^2\big(\frac{1}{2}+I_1I_0^2\big)\subset(0,\infty),
\ee
we construct, for each component function $f$ appearing in \eqref{varphi-eq} and \eqref{defindex}, an interval $[f](h,I_1)$ such that
\be\label{eqn:poly}
f(h,\frac{1}{2}h^2+I_1h^4)\subset [f](h,I_1)\qquad\text{for }h\in I_0,
\ee
where $[f](h,I_1)$ is a polynomial in $\sqrt{h}$ whose leading coefficient is interval-valued and whose remaining coefficients are real and determined by Taylor expansion.

Applying \eqref{eqn:poly} to the component functions in \eqref{varphi-eq} and \eqref{defindex}, we obtain, for $\varphi\in \tfrac{1}{2}h^2+I_1h^4$, the following simultaneous enclosures 
\be\label{simultaneous_enclosure}
\left\{\begin{aligned}&g(h,\varphi)\in g(h,\frac{1}{2}h^2+I_1h^4)\subset [g](h,I_1)\\&
 {\rm ind}(h,\varphi)\in {\rm ind}(h,\frac{1}{2}h^2+I_1h^4)\subset [{\rm ind}](h,I_1)\end{aligned}\right.\qquad\text{for }h\in I_0,
\ee
where $[g](h,I_1)$ and $ [{\rm ind}](h,I_1)$ are rational functions of $\sqrt{h}$ with interval-valued coefficients.

We use validated numerics to find $a<b$ such that $I_1=[a,b]$ satisfies \eqref{defI2} and
\be\label{idea1:validatenumerics}
[g](h,\{a\})\subset(-\infty,0)\quad\text{and}\quad [g](h,\{b\})\subset(0,\infty)\qquad\text{for }h\in I_0.
\ee
By the intermediate value theorem and the uniqueness of the positive solution of \eqref{varphi-eq}, we have
\be\label{mainidea1}
\varphi(h)\in\frac{1}{2}h^2+[a,b]h^4\qquad\text{for }h\in I_0.
\ee
Consequently, by \eqref{simultaneous_enclosure}, $\mathrm{ind}(h,\varphi(h))\in[\mathrm{ind}](h,I_1)$. Since the prefactor in \eqref{defbeta} is positive, it suffices to verify that 
\be\label{idea2:validatenumerics}
0\notin[\mathrm{ind}](h,I_1)\qquad \text{for }h\in I_0.
\ee

The key observation is that both \eqref{idea1:validatenumerics} and \eqref{idea2:validatenumerics} can be verified using expressions regular at $h=0$. Indeed, as shown in \eqref{def[g]} and \eqref{def[ind]}, we can factor out $h^{9/2}$ from $[g](h,I_1)$ and $h^{-2}$ from $[\mathrm{ind}](h,I_1)$, respectively. Since both factors are positive for $h>0$, it suffices to verify the resulting conditions on the closed interval $[0,h_0]$.

\medskip
\noindent\textbf{Rigorous enclosures of functions.} Consider
\be\label{enclosure0}
h\in I_0\qquad\text{and}\qquad \varphi\in \frac{1}{2}h^2+I_1h^4\subset I_2.
\ee
We now construct the polynomial enclosures \eqref{eqn:poly} for the following nine functions appearing in \eqref{varphi-eq} and \eqref{defindex}:
\[
\sqrt{\varphi},\; \sqrt{\varphi+1},\;\sqrt{\varphi+2},\;\tah(h),\;\tah(2h),\;\sqrt{\tah(h)},\;\sqrt{\tah(h\varphi)},\;\sqrt{\tah(h(\varphi+1))},\;\sqrt{\tah(h(\varphi+2))}.
\]
In the Taylor expansions about zero below, we assume that $I$ is an interval with $x\in I$ and $0\in\overline{I}$. For $f_1(x;a):=\sqrt{x+a}$ with $a>0$, we further require that $\inf I>-a$. By Taylor's theorem with the Lagrange form of the remainder, we have
\be\label{taylorpolynomial1}
\sqrt{x+a}=\sqrt{a}+f_1^{(1)}(\tilde{x};a)x\in \sqrt{a}+f_1^{(1)}(I;a)x
\ee
and
\be\label{taylorpolynomial2}
\sqrt{x+a}=\sqrt{a}+\frac{1}{2\sqrt{a}}x+\frac{f_1^{(2)}(\bar{x};a)}{2}x^2\in \sqrt{a}+\frac{1}{2\sqrt{a}}x+\frac{f_1^{(2)}(I;a)}{2}x^2,
\ee
where $\tilde{x}$ and $\bar{x}$ lie between $0$ and $x$. In view of \eqref{enclosure0}, we apply \eqref{taylorpolynomial2} with $x=\varphi$ and $I=I_2$ to obtain
\ba \label{enclosure1}
\sqrt{\varphi+1}\in&\,1+\frac{1}{2}\Big(\frac{1}{2}h^2+I_1h^4\Big)+\frac{f_1^{(2)}(I_2;1)}{2}\Big(\frac{1}{2}h^2+I_1h^4\Big)^2\subset 1+\frac{1}{4}h^2+J_1h^4,\\
\sqrt{\varphi+2}\in&\,\sqrt{2}+\frac{1}{2\sqrt{2}}\Big(\frac{1}{2}h^2+I_1h^4\Big)+\frac{f_1^{(2)}(I_2;2)}{2}\Big(\frac{1}{2}h^2+I_1h^4\Big)^2\subset \sqrt{2}+\frac{1}{4\sqrt{2}}h^2+J_2h^4,
\ea 
where
\be
\label{defJ1J2}
J_1:=\frac{1}{2}I_1+\frac{1}{2}f_1^{(2)}(I_2;1)\Big(\frac{1}{2}+I_1I_0^2\Big)^2,\quad J_2:=\frac{1}{2\sqrt{2}}I_1+\frac{1}{2}f_1^{(2)}(I_2;2)\Big(\frac{1}{2}+I_1I_0^2\Big)^2.
\ee
Factoring out $h$ from $\sqrt{\varphi}$ in view of \eqref{enclosure0} and applying \eqref{taylorpolynomial1}, we obtain
\ba \label{enclosure2}
\sqrt{\varphi}\in h\sqrt{\frac{1}{2}+I_1h^2} \subset h \Big(\frac{1}{\sqrt{2}}+f_1^{(1)}\Big(I_1I_0^2;\frac{1}{2}\Big)I_1h^2\Big)=:\frac{1}{\sqrt{2}}h+J_3h^3.
\ea
Here $\inf(I_1I_0^2)>-\tfrac{1}{2}$ by \eqref{defI2}. Similarly, for $f_2(x):=\tah(x)$, we have
\be\label{taylorpolynomial3}
\tah(x)=x+\frac{f_2^{(2)}(\tilde{x})}{2}x^2\in x+\frac{f_2^{(2)}(I)}{2}x^2
\ee
and
\be \label{taylorpolynomial4}
\tah(x)=x-\frac{1}{3}x^3+\frac{f_2^{(5)}(\bar{x})}{120}x^5\in x-\frac{1}{3}x^3+\frac{f_2^{(5)}(I)}{120}x^5.
\ee
Applying \eqref{taylorpolynomial4}, we readily deduce that
\ba\label{enclosure3}
\tah(h)\in&\,h-\frac{1}{3}h^3+\frac{f_2^{(5)}(I_0)}{120}h^5 =:h-\frac{1}{3}h^3+J_4 h^5, \\
\tah(2h)\in&\,2h-\frac{8}{3}h^3+\frac{4f_2^{(5)}(2I_0)}{15}h^5 =:2h-\frac{8}{3}h^3+J_5h^5 .
\ea
Using \eqref{enclosure3} to enclose $\tah(h)/h$ and applying \eqref{taylorpolynomial2} with $a=1$, we obtain
\ba  \label{enclosure4}
\sqrt{\tah(h)}\in&\,\sqrt{h}\sqrt{1-\frac{1}{3}h^2+J_4 h^4}\\\subset&\,\sqrt{h}\left(1+\frac{1}{2}\Big(-\frac{1}{3}h^2+J_4 h^4\Big)+\frac{f_1^{(2)}\big(-\frac{1}{3}I_0^2+J_4 I_0^4;1\big)}{2}\Big(-\frac{1}{3}h^2+J_4 h^4\Big)^2\right)\\
\subset&\,h^{\frac{1}{2}}-\frac{1}{6}h^{\frac{5}{2}}+J_6h^{\frac{9}{2}},
\ea 
where we assume $\inf(-\tfrac{1}{3}I_0^2+J_4 I_0^4)>-1$ and set
\be\label{defJ6}
J_6:=\frac{1}{2}J_4+\frac{f_1^{(2)}\big(-\frac{1}{3}I_0^2+J_4 I_0^4;1\big)}{2}\Big(-\frac{1}{3}+J_4 I_0^2\Big)^2.
\ee 

We make further computations to obtain that
\ba \label{enclosure5} 
\sqrt{\tah(h\varphi)}\in\,&\sqrt{\tah\Big(\frac{1}{2}h^3+I_1h^5\Big)}\\
\subset\,&\sqrt{\frac{1}{2}h^3+I_1h^5+\frac{1}{2}f_2^{(2)}(I_0I_2)\Big(\frac{1}{2}h^3+I_1h^5\Big)^2}\\
\subset\,&\sqrt{\frac{1}{2}h^3+J_7h^5}\subset\,\frac{1}{\sqrt{2}}h^{\frac{3}{2}}+J_8h^{\frac{7}{2}},\\
\sqrt{\tah(h(\varphi+1))}\in\,&\sqrt{\tah\Big(h+\frac{1}{2}h^3+I_1h^5\Big)}\\
\subset\,&\sqrt{h+\frac{1}{2}h^3+I_1h^5-\frac{1}{3}\Big(h+\frac{1}{2}h^3+I_1h^5\Big)^3+\frac{f_2^{(5)}\big(I_0(I_2+1)\big)}{120}\Big(h+\frac{1}{2}h^3+I_1h^5\Big)^5}\\
\subset\,&\sqrt{h+\frac{1}{6}h^3+J_9h^5}\subset h^{\frac{1}{2}}+\frac{1}{12}h^{\frac{5}{2}}+J_{10}h^{\frac{9}{2}},\\
\sqrt{\tah(h(\varphi+2))}\in\,&\sqrt{\tah\Big(2h+\frac{1}{2}h^3+I_1h^5\Big)}\\
\subset\,&\sqrt{2h+\frac{1}{2}h^3+I_1h^5-\frac{1}{3}\Big(2h+\frac{1}{2}h^3+I_1h^5\Big)^3+\frac{f_2^{(5)}\big(I_0(I_2+2)\big)}{120}\Big(2h+\frac{1}{2}h^3+I_1h^5\Big)^5}\\
\subset\,&\sqrt{2h-\frac{13}{6}h^3+J_{11}h^5}\subset \sqrt{2}h^{\frac{1}{2}}-\frac{13}{12\sqrt{2}}h^{\frac{5}{2}}+J_{12}h^{\frac{9}{2}},
\ea
where
\begingroup
\allowdisplaybreaks
\begin{align*}
J_7:=&\,I_1+\frac{1}{2}f_2^{(2)}(I_0I_2)\Big(\frac{1}{4}I_0+I_1I_0^3+I_1^2I_0^5\Big),\\
J_8:=&\,f_1^{(1)}\Big(J_7I_0^2;\frac{1}{2}\Big)J_7,\\
J_9:=&\,I_1-\frac{1}{24}(1+2I_1I_0^2 )(12+ 6I_0^2 + 12I_1I_0^4 + I_0^4  + 4I_1I_0^6+4I_1^2I_0^8)\\*
&\,+\frac{1}{120}f_2^{(5)}\big(I_0(I_2+1)\big)\Big(1+\frac{1}{2}I_0^2+I_1I_0^4\Big)^5,\\
J_{10}:=&\,\frac{1}{2}J_9+\frac{1}{2}f_1^{(2)}\Big(\frac{1}{6}I_0^2+J_9I_0^4;1\Big)\Big(\frac{1}{6}+J_9I_0^2\Big)^2,\\
J_{11}:=&\,I_1-\frac{1}{24}(1+2I_1I_0^2 )(48+ 12I_0^2 + 24I_1I_0^4 + I_0^4  + 4I_1I_0^6+4I_1^2I_0^8)\\*
&\,+\frac{1}{120}f_2^{(5)}\big(I_0(I_2+2)\big)\Big(2+\frac{1}{2}I_0^2+I_1I_0^4\Big)^5,\\
J_{12}:=&\,\frac{1}{2\sqrt{2}}J_{11}+\frac{1}{2}f_1^{(2)}\Big(-\frac{13}{6}I_0^2+J_{11}I_0^4;2\Big)\Big(-\frac{13}{6}+J_{11}I_0^2\Big)^2.
\end{align*}
\endgroup
Here we assume $\inf(J_7I_0^2)>-\tfrac{1}{2}$, $\inf(\tfrac{1}{6}I_0^2+J_9I_0^4)>-1$, and $\inf(-\tfrac{13}{6}I_0^2+J_{11}I_0^4)>-2$.

For fixed $h$ and $\varphi$ satisfying \eqref{enclosure0}, we use the same remainder coefficient $j_k\in J_k$ at each occurrence of a given function. We first simplify the expressions algebraically and then evaluate them by interval arithmetic.

Substituting \eqref{enclosure1}, \eqref{enclosure2}, \eqref{enclosure4}, and \eqref{enclosure5} into \eqref{varphi-eq}, we find that the terms of orders $h^{1/2}$ and $h^{5/2}$ cancel, leaving
\ba 
\label{def[g]}
g(h,\frac{1}{2}h^2+I_1h^4)
&\subset\, h^{\frac{9}{2}}\Big(J_2J_{12}h^4+ \big(- \frac{13\sqrt{2}}{24}J_2 + J_3J_8+\frac{\sqrt{2}}{8}J_{12} \big)h^2\\
& \quad\quad\;\;+\sqrt{2}J_2  + \frac{\sqrt{2}}{2}(J_3 + J_8) - 2J_6+ \sqrt{2}J_{12} - \frac{13}{96}\Big)\\
&=:\,h^{\frac{9}{2}}[\tilde{g}](h,I_1)=:[g](h,I_1).
\ea
Since $h^{9/2}>0$ for $h\in I_0$, condition \eqref{idea1:validatenumerics} is equivalent to
\be\label{reducecond1}
[\tilde{g}](h,\{a\})\subset(-\infty,0)\quad\text{and}\quad [\tilde{g}](h,\{b\})\subset(0,\infty)\qquad\text{for }h\in I_0.
\ee
Similarly, substituting \eqref{enclosure1}, \eqref{enclosure2}, \eqref{enclosure3}, \eqref{enclosure4}, and \eqref{enclosure5} into \eqref{defindex}, we obtain
\ba 
\label{def[ind]}
{\rm ind}(h,\frac{1}{2}h^2+I_1h^4)\subset h^{-2}\frac{[\widetilde{\rm ind}]_{{\rm top}}(h,I_1)}{[\widetilde{\rm ind}]_{{\rm bot}}(h,I_1)}=:h^{-2}[\widetilde{\rm ind}](h,I_1)=:[{\rm ind}](h,I_1),
\ea
where the numerator and denominator are polynomials in $h^2$ of degrees $27$ and $26$, respectively, and their constant terms read
\ba\label{lowest}
[\widetilde{\rm ind}]_{{\rm top}}(0,I_1)&=1451188224\big(-48J_1-24\sqrt{2}J_3+48J_6-24\sqrt{2}J_8-48J_{10}-185\big),\\
[\widetilde{\rm ind}]_{{\rm bot}}(0,I_1)&=1451188224\times256.
\ea
The full expressions for both polynomials are given in the companion code~\cite{Code}.

Since $h^{-2}>0$ for $h\in I_0$, it follows from \eqref{def[ind]} that
\be\label{reducecond2}
0\notin [{\rm ind}](h,I_1)\quad \text{iff}\quad 0\notin [\widetilde{\rm ind}](h,I_1).
\ee
Since by \eqref{lowest} the denominator in \eqref{def[ind]} is nonvanishing at $h=0$, $[\widetilde{\rm ind}](h,I_1)$ is regular there. We can therefore verify the latter condition in \eqref{reducecond2} by interval arithmetic on the closed interval $[0,h_0]$, provided that the denominator enclosure excludes zero throughout this interval.

\medskip

\noindent\textbf{Validated numerics.} With the preparations of the previous subsection, we now implement our main idea using INTLAB \cite{Ru99a}. Note that all numbers and intervals used in the companion script file \texttt{validated\_numerics.m} are replaced by their corresponding INTLAB intervals to ensure the rigor of the computations. All intervals $I$ used to evaluate $f_1^{(n)}(I;a)$ in the computation of $J_1,\ldots,J_{12}$ satisfy $\inf I>-a$.

\begin{lemma}\label{lem:rigorI1}
For $h\in(0,0.1]$, the unique positive solution $\varphi(h)$ of $g(h,\cdot)=0$ (see \eqref{varphi-eq}) satisfies
\[
\varphi(h)\in \frac{1}{2}h^2+\big[-\frac{7}{24}-0.03,-\frac{7}{24}+0.4\big]h^4.
\]
\end{lemma}
\begin{proof}
Recalling the formula for $[\tilde{g}](h,I_1)$ in \eqref{def[g]}, we obtain by an INTLAB computation 
\[
\begin{aligned}
&[\tilde{g}]\big({\rm infsup}(0,0.1),-7*\text{\texttt{intval('1')}}/24+\text{\texttt{intval('-0.03')}}\big)\\
\subset&\,[-0.76892255788828,-0.00396141386032], \\
&[\tilde{g}]\big({\rm infsup}(0,0.1),-7*\text{\texttt{intval('1')}}/24+\text{\texttt{intval('0.4')}}\big)\\
\subset&\,[0.08986902613532, 0.84921278341169], 
\end{aligned}
\]
validating that 
\[
[\tilde{g}]\big([0,0.1],\big\{-\frac{7}{24}-0.03\big\}\big)\subset\,(-\infty,0)\quad \text{and}\quad [\tilde{g}]\big([0,0.1],\big\{-\frac{7}{24}+0.4\big\}\big)\subset\,(0,\infty),
\]
whence by \eqref{reducecond1} 
\[
[g]\big((0,0.1],\big\{-\frac{7}{24}-0.03\big\}\big)\subset\,(-\infty,0)\quad \text{and}\quad [g]\big((0,0.1],\big\{-\frac{7}{24}+0.4\big\}\big)\subset\,(0,\infty).
\]
This verifies \eqref{idea1:validatenumerics}, and the lemma follows from \eqref{mainidea1}.
\end{proof}
\begin{theorem}\label{Thmsmall}
For $h\in(0,0.1]$, we have $\beta_1^{(2)}(h)\neq 0$.
\end{theorem}
\begin{proof}
In view of Lemma~\ref{lem:rigorI1}, it suffices to verify \eqref{idea2:validatenumerics}, namely,
\[
0\notin [{\rm ind}]\big(h,\big[-\frac{7}{24}-0.03,-\frac{7}{24}+0.4\big]\big),\quad \text{for} \quad h\in (0,0.1],
\]
where $[{\rm ind}](h,I_1)$ is constructed in \eqref{def[ind]}. By \eqref{reducecond2}, the verification amounts to showing 
\[
0\notin [\widetilde{\rm ind}]\big(h,\big[-\frac{7}{24}-0.03,-\frac{7}{24}+0.4\big]\big),\quad \text{for} \quad h\in (0,0.1].
\]
The latter follows from the INTLAB computation
\[
\begin{aligned}
&[\widetilde{\rm ind}]\big({\rm infsup}(0,0.1),-7*\text{\texttt{intval('1')}}/24+{\rm infsup}(-0.03,0.4)
\big)\\
\subset&\,[-0.76404209442124,-0.50449006607356].
\end{aligned}
\]
\end{proof}
\section{Computer-assisted proof of \texorpdfstring{$\beta_1^{(2)}(h)\neq 0$ for $h\in[h_0,h_1]$}{β₁⁽²⁾(h) ≠ 0 for h ∈ [h₀, h₁]}}\label{largeregime}
It remains to show that $\beta_1^{(2)}(h)\neq 0$ for $h\in[h_0,h_1]$, where we take $h_0=0.1$ and $h_1=1.5>h_{\rm BF}$. We subdivide $[0.1,1.5]$ into $62{,}600$ subintervals and verify on each subinterval that $\beta_1^{(2)}(\cdot)$ does not vanish. Consider one such subinterval $I$. We apply the Newton--Kantorovich theorem (see, for instance, \cite[Appendix~G]{HY2023}) to determine an interval $J$ that rigorously encloses the unique positive solution $\varphi(h)$ of $g(h,\cdot)=0$ (see \eqref{varphi-eq}) for $h\in I$. This ensures that ${\rm ind}(h,\varphi(h))\in {\rm ind}(I,J)$ for $h\in I$, whence $0\notin {\rm ind}(I,J)$ implies $0\notin\beta_1^{(2)}(I)$. For each such interval $I$, we construct $J$ in the companion function file \texttt{varphi\_enclosure.m}. The computation at the end of \texttt{validated\_numerics.m} verifies that $0\notin {\rm ind}(I,J)$ for every subinterval $I$, completing the proof.

\medskip
\noindent\textbf{A remark on the history of this note.} On December 24, 2026, Evidence~Press~\cite{EP26} released an anonymous computer-assisted proof of the main theorem. The author learned of this result two days later, which prompted him to complete the present note. The two proofs use the same index $\beta_1^{(2)}(h)$ but treat the shallow-water limit by entirely different methods. The simultaneous enclosure method of Section~\ref{smallregime} relies on Taylor expansions with interval-valued remainders on the real axis. The other proof uses Rouch\'e's theorem and the maximum modulus principle to bound $\sqrt{h}\,\beta_1^{(2)}(h)$ on a complex disk.

To document the chronology, the author has archived the draft of August 28, 2024, and the accompanying code on Zenodo~\cite{24Draft}. The draft already contained all the ingredients of the proof, including the analysis and numerical verifications in Sections~\ref{smallregime} and~\ref{largeregime}. Only the abstract and part of the introduction remained to be written.

\bibliographystyle{amsplain}
\bibliography{Stokes_2d}

@article {review,
    AUTHOR = {Haziot, Susanna V. and Hur, Vera Mikyoung and Strauss, Walter
              A. and Toland, J. F. and Wahl\'en, Erik and Walsh, Samuel and
              Wheeler, Miles H.},
     TITLE = {Traveling water waves---the ebb and flow of two centuries},
   JOURNAL = {Quart. Appl. Math.},
  FJOURNAL = {Quarterly of Applied Mathematics},
    VOLUME = {80},
      YEAR = {2022},
    NUMBER = {2},
     PAGES = {317--401},
      ISSN = {0033-569X,1552-4485},
   MRCLASS = {35C07 (76B15 76B25 76B47)},
  MRNUMBER = {4406719},
       DOI = {10.1090/qam/1614},
       URL = {https://doi.org/10.1090/qam/1614},
}

@article {Berti2022,
    AUTHOR = {Berti, Massimiliano and Maspero, Alberto and Ventura, Paolo},
     TITLE = {Full description of {B}enjamin-{F}eir instability of {S}tokes
              waves in deep water},
   JOURNAL = {Invent. Math.},
  FJOURNAL = {Inventiones Mathematicae},
    VOLUME = {230},
      YEAR = {2022},
    NUMBER = {2},
     PAGES = {651--711},
      ISSN = {0020-9910,1432-1297},
   MRCLASS = {35Q30 (76D05 76M22)},
  MRNUMBER = {4493325},
MRREVIEWER = {De\ Huang},
       DOI = {10.1007/s00222-022-01130-z},
       URL = {https://doi.org/10.1007/s00222-022-01130-z},
}

@article {BM-BF,
    AUTHOR = {Bridges, Thomas J. and Mielke, Alexander},
     TITLE = {A proof of the {B}enjamin-{F}eir instability},
   JOURNAL = {Arch. Ration. Mech. Anal.},
  FJOURNAL = {Archive for Rational Mechanics and Analysis},
    VOLUME = {133},
      YEAR = {1995},
    NUMBER = {2},
     PAGES = {145--198},
      ISSN = {0003-9527},
   MRCLASS = {76E30 (35B35 35Q35 58F39)},
  MRNUMBER = {1367360},
MRREVIEWER = {J.\ E.\ Marsden},
       DOI = {10.1007/BF00376815},
       URL = {https://doi.org/10.1007/BF00376815},
}

@article {creedon2023proof,
    AUTHOR = {Creedon, Ryan P. and Nguyen, Huy Q. and Strauss, Walter A.},
     TITLE = {Proof of the transverse instability of {S}tokes waves},
   JOURNAL = {Ann. PDE},
    VOLUME = {11},
      YEAR = {2025},
    NUMBER = {1},
     PAGES = {Paper No. 4, 54},
       DOI = {10.1007/s40818-024-00188-7},
       URL = {https://doi.org/10.1007/s40818-024-00188-7},
}

@article {CNS25,
    AUTHOR = {Creedon, Ryan P. and Nguyen, Huy Q. and Strauss, Walter A.},
     TITLE = {{S}tokes waves are unstable, even very small ones},
   JOURNAL = {EMS Surv. Math. Sci.},
    VOLUME = {12},
      YEAR = {2025},
    NUMBER = {1},
     PAGES = {71--78},
       DOI = {10.4171/EMSS/90},
       URL = {https://doi.org/10.4171/EMSS/90},
}

@article {CNS26,
    AUTHOR = {Creedon, Ryan P. and Nguyen, Huy Q. and Strauss, Walter A.},
     TITLE = {Transverse instability of {S}tokes waves at finite depth},
   JOURNAL = {SIAM J. Math. Anal.},
    VOLUME = {58},
      YEAR = {2026},
    NUMBER = {1},
     PAGES = {661--697},
       DOI = {10.1137/24M1684372},
       URL = {https://doi.org/10.1137/24M1684372},
}

@article {JRSY25,
    AUTHOR = {Jiao, Ziang and Rodrigues, L. Miguel and Sun, Changzhen and Yang, Zhao},
     TITLE = {Small-amplitude finite-depth {S}tokes waves are transversally unstable},
   JOURNAL = {Comm. Math. Phys.},
    VOLUME = {406},
      YEAR = {2025},
    NUMBER = {10},
     PAGES = {Paper No. 255, 38},
       DOI = {10.1007/s00220-025-05428-w},
       URL = {https://doi.org/10.1007/s00220-025-05428-w},
}

@inproceedings {Ber26,
    AUTHOR = {Berti, Massimiliano},
     TITLE = {Long time dynamics of space periodic water waves},
 BOOKTITLE = {Proceedings of the {International Congress of Mathematicians} 2026},
    VOLUME = {5},
 PUBLISHER = {SIAM},
   ADDRESS = {Philadelphia, PA},
      YEAR = {2026},
     PAGES = {213--233},
       DOI = {10.1137/25M1802547},
       URL = {https://doi.org/10.1137/25M1802547},
}

@misc {BMR26,
    AUTHOR = {Berti, Massimiliano and Maspero, Alberto and Radakovic, Antonio Milosh},
     TITLE = {{McLean} resonances and {$3d$} spectral instability of {S}tokes waves},
HOWPUBLISHED = {\href{https://arxiv.org/abs/2607.01939}{arXiv:2607.01939}},
      YEAR = {2026},
    EPRINT = {2607.01939},
    ARCHIVEPREFIX = {arXiv},
}

@misc {EP26,
    AUTHOR = {Anonymous},
     TITLE = {Small {Stokes} waves are spectrally unstable at every finite depth: a computer-assisted proof for the order-two isola coefficient},
HOWPUBLISHED = {\href{https://evidencepress.org/releases/stokes-waves-unstable-at-every-finite-depth/}{Evidence~Press}, Zenodo, \href{https://doi.org/10.5281/zenodo.25593144}{doi:10.5281/zenodo.25593144}},
      YEAR = {2026},
      NOTE = {Version 0.1.0-candidate},
       DOI = {10.5281/zenodo.25593144},
}

@misc {24Draft,
    AUTHOR = {Yang, Zhao},
     TITLE = {All {Stokes} waves of small amplitude in water of finite depth are longitudinally unstable ({August} 2024 draft)},
HOWPUBLISHED = {Zenodo, \href{https://doi.org/10.5281/zenodo.25716913}{doi:10.5281/zenodo.25716913}},
      YEAR = {2026},
       DOI = {10.5281/zenodo.25716913},
}

@misc {Code,
    AUTHOR = {Yang, Zhao},
     TITLE = {Small-amplitude finite-depth {Stokes} waves are longitudinally unstable: validated numerics part},
HOWPUBLISHED = {Computer software, version~1, Zenodo, \href{https://doi.org/10.5281/zenodo.25718250}{doi:10.5281/zenodo.25718250}},
      YEAR = {2026},
       DOI = {10.5281/zenodo.25718250},
}

@misc {RSY26,
    AUTHOR = {Rodrigues, L. Miguel and Sun, Changzhen and Yang, Zhao},
     TITLE = {Spectral instability of finite-depth {S}tokes waves of arbitrary amplitude},
HOWPUBLISHED = {\href{https://arxiv.org/abs/2612.24996}{arXiv:2612.24996}},
      YEAR = {2026},
    EPRINT = {2612.24996},
    ARCHIVEPREFIX = {arXiv},
}

@unpublished {RSng,
    AUTHOR = {Rodrigues, L. Miguel and Sun, Changzhen},
     TITLE = {Nonlinear instability of finite-depth {S}tokes waves of arbitrary amplitude},
      NOTE = {Forthcoming},
}

@article {HY2023,
    AUTHOR = {Hur, Vera Mikyoung and Yang, Zhao},
     TITLE = {Unstable {S}tokes waves},
   JOURNAL = {Arch. Ration. Mech. Anal.},
  FJOURNAL = {Archive for Rational Mechanics and Analysis},
    VOLUME = {247},
      YEAR = {2023},
    NUMBER = {4},
     PAGES = {Paper No. 62, 59},
      ISSN = {0003-9527,1432-0673},
   MRCLASS = {76B15 (35Q35)},
  MRNUMBER = {4600217},
MRREVIEWER = {Nikolay\ G.\ Kuznetsov},
       DOI = {10.1007/s00205-023-01889-2},
       URL = {https://doi.org/10.1007/s00205-023-01889-2},
}

@article {BMV24,
    AUTHOR = {Berti, Massimiliano and Maspero, Alberto and Ventura, Paolo},
     TITLE = {Stokes waves at the critical depth are modulationally
              unstable},
   JOURNAL = {Comm. Math. Phys.},
  FJOURNAL = {Communications in Mathematical Physics},
    VOLUME = {405},
      YEAR = {2024},
    NUMBER = {3},
     PAGES = {Paper No. 56, 67},
      ISSN = {0010-3616,1432-0916},
   MRCLASS = {76B15 (35C07 35Q35 76E17)},
  MRNUMBER = {4709095},
       DOI = {10.1007/s00220-023-04928-x},
       URL = {https://doi.org/10.1007/s00220-023-04928-x},
}

@article {BMV-BF,
    AUTHOR = {Berti, Massimiliano and Maspero, Alberto and Ventura, Paolo},
     TITLE = {Benjamin-{F}eir instability of {S}tokes waves in finite depth},
   JOURNAL = {Arch. Ration. Mech. Anal.},
  FJOURNAL = {Archive for Rational Mechanics and Analysis},
    VOLUME = {247},
      YEAR = {2023},
    NUMBER = {5},
     PAGES = {Paper No. 91, 54},
      ISSN = {0003-9527,1432-0673},
   MRCLASS = {76B15 (35Q35)},
  MRNUMBER = {4632837},
MRREVIEWER = {Maurizio\ Brocchini},
       DOI = {10.1007/s00205-023-01916-2},
       URL = {https://doi.org/10.1007/s00205-023-01916-2},
}

@article {Creedon_Deconinck_Trichtchenko_2022,
    AUTHOR = {Creedon, Ryan P. and Deconinck, Bernard and Trichtchenko,
              Olga},
     TITLE = {High-frequency instabilities of {S}tokes waves},
   JOURNAL = {J. Fluid Mech.},
  FJOURNAL = {Journal of Fluid Mechanics},
    VOLUME = {937},
      YEAR = {2022},
     PAGES = {Paper No. A24, 32},
      ISSN = {0022-1120,1469-7645},
   MRCLASS = {76B99},
  MRNUMBER = {4386807},
       DOI = {10.1017/jfm.2021.1119},
       URL = {https://doi.org/10.1017/jfm.2021.1119},
}

@article {Strauss-Nguyen,
    AUTHOR = {Nguyen, Huy Q. and Strauss, Walter A.},
     TITLE = {Proof of modulational instability of {S}tokes waves in deep
              water},
   JOURNAL = {Comm. Pure Appl. Math.},
  FJOURNAL = {Communications on Pure and Applied Mathematics},
    VOLUME = {76},
      YEAR = {2023},
    NUMBER = {5},
     PAGES = {1035--1084},
      ISSN = {0010-3640,1097-0312},
   MRCLASS = {76B15},
  MRNUMBER = {4569610},
MRREVIEWER = {Paolo\ Ventura},
}

@incollection{Ru99a,
   author = {Rump, {S.M.}},
   title = {{INTLAB - INTerval LABoratory}},
   editor = {Tibor Csendes},
   booktitle = {{Developments~in~Reliable Computing}},
   publisher = {Kluwer Academic Publishers},
   address = {Dordrecht},
   pages = {77--104},
   year = {1999},
}

@article{Stokes1847,
	author = {Stokes, George Gabriel},
	journal = {Trans. Camb. Philos. Soc.},
	pages = {441--455},
	title = {On the theory of oscillatory waves},
	volume = {8},
	year = {1847}}

@article{mclean_1982,
	author = {McLean, John W.},
	doi = {10.1017/S0022112082000172},
	journal = {J. Fluid Mech.},
	pages = {315--330},
	publisher = {Cambridge University Press},
	title = {Instabilities of finite-amplitude water waves},
	volume = {114},
	year = {1982}}

@article{BF;BF,
	author = {Benjamin, T. Brooke and Feir, J. E.},
	doi = {10.1017/S002211206700045X},
	journal = {J. Fluid Mech.},
	number = {3},
	pages = {417--430},
	publisher = {Cambridge University Press},
	title = {The disintegration of wave trains on deep water {P}art 1. {T}heory},
	volume = {27},
	year = {1967}}

@article{Benjamin;BF,
	author = {Benjamin, T. Brooke},
	doi = {10.1098/rspa.1967.0123},
	journal = {Proc. R. Soc. Lond. A},
	number = {1456},
	pages = {59--76},
	title = {Instability of periodic wavetrains in nonlinear dispersive systems},
	volume = {299},
	year = {1967}}

@article{Whitham;BF,
	author = {Whitham, G. B.},
	doi = {10.1017/S0022112067000424},
	fjournal = {Journal of Fluid Mechanics},
	issn = {0022-1120},
	journal = {J. Fluid Mech.},
	mrclass = {76.99},
	mrnumber = {208903},
	mrreviewer = {W. F. Ames},
	pages = {399--412},
	title = {Non-linear dispersion of water waves},
	url = {https://doi.org/10.1017/S0022112067000424},
	volume = {27},
	year = {1967}}

@article{McLean;finite-depth,
	author = {McLean, John W.},
	doi = {10.1017/S0022112082000184},
	journal = {J. Fluid Mech.},
	pages = {331--341},
	publisher = {Cambridge University Press},
	title = {Instabilities of finite-amplitude gravity waves on water of finite depth},
	volume = {114},
	year = {1982}}

@article{DO,
	author = {Deconinck, Bernard and Oliveras, Katie},
	doi = {10.1017/S0022112011000073},
	fjournal = {Journal of Fluid Mechanics},
	issn = {0022-1120},
	journal = {J. Fluid Mech.},
	mrclass = {76E20 (76B15)},
	mrnumber = {2801039},
	pages = {141--167},
	title = {The instability of periodic surface gravity waves},
	url = {https://doi.org/10.1017/S0022112011000073},
	volume = {675},
	year = {2011}}

@article {CS2023,
    AUTHOR = {Chen, Gong and Su, Qingtang},
     TITLE = {Nonlinear modulational instabililty of the {S}tokes waves in
              2{D} full water waves},
   JOURNAL = {Comm. Math. Phys.},
  FJOURNAL = {Communications in Mathematical Physics},
    VOLUME = {402},
      YEAR = {2023},
    NUMBER = {2},
     PAGES = {1345--1452},
      ISSN = {0010-3616,1432-0916},
   MRCLASS = {35Q30 (76D07 76E30)},
  MRNUMBER = {4627323},
       DOI = {10.1007/s00220-023-04747-0},
       URL = {https://doi.org/10.1007/s00220-023-04747-0},
}

@misc{berti2024infinitelyisolasmodulationalinstability,
      title={Infinitely many isolas of modulational instability for {Stokes} waves}, 
      author={Massimiliano Berti and Livia Corsi and Alberto Maspero and Paolo Ventura},
      howpublished={\href{https://arxiv.org/abs/2405.05854v3}{arXiv:2405.05854v3}},
      year={2025},
      eprint={2405.05854v3},
      archivePrefix={arXiv},
      primaryClass={math.AP},
      url={https://arxiv.org/abs/2405.05854v3}, 
}

@article {BMV25,
    AUTHOR = {Berti, Massimiliano and Maspero, Alberto and Ventura, Paolo},
     TITLE = {First isola of modulational instability of {S}tokes waves in deep water},
   JOURNAL = {EMS Surv. Math. Sci.},
    VOLUME = {12},
      YEAR = {2025},
    NUMBER = {1},
     PAGES = {79--122},
       DOI = {10.4171/EMSS/91},
       URL = {https://doi.org/10.4171/EMSS/91},
    EPRINT = {2401.14689},
    ARCHIVEPREFIX = {arXiv},
    PRIMARYCLASS = {math.AP},
}

@article {BCMV26,
    AUTHOR = {Berti, Massimiliano and Corsi, Livia and Maspero, Alberto and Ventura, Paolo},
     TITLE = {On higher order isolas of unstable {S}tokes waves},
   JOURNAL = {Boll. Unione Mat. Ital.},
    VOLUME = {19},
      YEAR = {2026},
    NUMBER = {2},
     PAGES = {493--512},
       DOI = {10.1007/s40574-025-00500-8},
       URL = {https://doi.org/10.1007/s40574-025-00500-8},
    EPRINT = {2501.01390},
    ARCHIVEPREFIX = {arXiv},
    PRIMARYCLASS = {math.AP},
}

@article{creedon_deconinck_2023, title={A high-order asymptotic analysis of the {B}enjamin--{F}eir instability spectrum in arbitrary depth}, volume={956}, DOI={10.1017/jfm.2022.1031}, journal={J. Fluid Mech.}, publisher={Cambridge University Press}, author={Creedon, Ryan P. and Deconinck, Bernard}, year={2023}, pages={A29}}

\end{document}